\documentclass[a4paper]{amsart}

\usepackage{amsfonts, amsmath, amssymb, amsthm, epsfig}
\usepackage{thmtools} 
\usepackage[british]{babel}
\usepackage[T1]{fontenc}
\usepackage{standalone,subcaption}
\usepackage[pagebackref=true, hidelinks]{hyperref}
\usepackage[alphabetic, nobysame, backrefs]{amsrefs}
\usepackage[framemethod=TikZ]{mdframed}
\usepackage{todonotes}
\usepackage{color}
\usepackage{lipsum}
\usepackage{tikz}
\usepackage{tikz-3dplot}
\usepackage{tikz-cd}
\usepackage{etoolbox}
\usepackage{mathtools}
\usepackage{xspace}
\usepackage[dvipsnames]{xcolor}
\usepackage{comment}
\tdplotsetmaincoords{20}{110}
\usepackage[capitalize]{cleveref}

\renewcommand{\epsilon}{\varepsilon}

\newcommand\emptyarg{{}\cdot{}}

\DeclarePairedDelimiterX\norm[1]\lVert\rVert{
	\ifblank{#1}{\emptyarg}{#1}
}
\DeclarePairedDelimiterX\abs[1]\lvert\rvert{
	\ifblank{#1}{\emptyarg}{#1}
}

\DeclarePairedDelimiterX\scalar[2]\langle\rangle{
	\ifblank{#1}{\emptyarg}{#1}, \ifblank{#2}{\emptyarg}{#2}
}

\DeclarePairedDelimiter\set\{\}

\newcommand\restrict[2]{{
\left.\kern-\nulldelimiterspace 
#1 
\vphantom{|} 
\right|_{#2} 
}}

\def\coloneq{\coloneqq}

\NewDocumentCommand{\ZZ}{o}{\IfNoValueTF{#1}{\mathbb Z}{\mathbb Z/#1\mathbb Z}}

\NewDocumentCommand{\tuple}{m O{1} m}{#1_#2, \dots, #1_#3}

\NewDocumentCommand{\range}{O{1} m}{\set{#1, \dots, #2}}

\DeclarePairedDelimiterX\presentation[2]\langle\rangle{
	#1 \ifblank{#2}{}{| #2}
}

\NewDocumentCommand{\finitetype}{o}{\ensuremath{\IfValueTF{#1}{F_{#1}}{F}}\xspace}

\NewDocumentCommand{\shortexactsequence}{m O{} m O{} m}{
	\begin{tikzcd}[ampersand replacement=\&]
		1 \arrow[r] \& #1 \arrow[r, "#2"] \& #3 \arrow[r, "#4"] \& #5 \arrow[r] \& 1
	\end{tikzcd}
}

\newcommand{\flag}[1]{L}

\DeclarePairedDelimiterXPP{\Inv}[1]{}(){^{-1}}{#1}

\DeclareMathOperator{\coflink}{cof\hspace{0cm}Lk}
\DeclareMathOperator{\flink}{f\hspace{0cm}Lk}
\DeclareMathOperator{\link}{Lk}
\NewDocumentCommand{\linkup}{o m}{\link_\uparrow(#2 \IfValueT{#1}{;#1})}
\NewDocumentCommand{\linkdown}{o m}{\link_\downarrow(#2 \IfValueT{#1}{;#1})}
\NewDocumentCommand{\flinkup}{o m}{\flink_\uparrow(#2 \IfValueT{#1}{;#1})}
\NewDocumentCommand{\flinkdown}{o m}{\flink_\downarrow(#2 \IfValueT{#1}{;#1})}
\NewDocumentCommand{\coflinkup}{o m}{\coflink_\uparrow(#2 \IfValueT{#1}{;#1})}
\NewDocumentCommand{\coflinkdown}{o m}{\coflink_\downarrow(#2 \IfValueT{#1}{;#1})}

\newtheorem{lemma}{Lemma}
\newtheorem{proposition}[lemma]{Proposition}

\newtheorem{thm}[lemma]{Theorem}
\newtheorem{corollary}[lemma]{Corollary}

\newtheorem{question}[lemma]{Question}

\theoremstyle{remark}
\newtheorem{remark}[lemma]{Remark}

\theoremstyle{definition}
\newtheorem{definition}[lemma]{Definition}

\newcounter{MainTheorems}

\crefformat{enumi}{#2\textup{(#1)}#3}
\crefmultiformat{enumi}{#2\textup{(#1)}#3}{,~#2\textup{(#1)}#3}{,~#2\textup{(#1)}#3}{ and~#2\textup{(#1)}#3}

\newcounter{joncomments}

\usetikzlibrary{calc}
\newcommand{\Z}{\mathbb{Z}}
\usepackage{array}
\newcolumntype{C}{>{$}c<{$}} 
	\newcolumntype{R}{>{$}r<{$}} 

\usetikzlibrary{decorations.markings}
\usetikzlibrary{arrows}
\usetikzlibrary{arrows.meta, positioning}
\usetikzlibrary{patterns}

\calclayout

\newbox\pairbox
\def\pair<#1,#2>{{\mathsurround=0pt
    \setbox\pairbox\hbox{$\left\langle#1,\;#2\right\rangle$}
    \left\langle\kern-0.35\ht\pairbox
      \copy\pairbox\kern-0.35\ht\pairbox\right\rangle}}

\author[J. Fari\~{n}a-Asategui, J. Merladet Urig\"uen and A. Ng]{Jorge Fari\~{n}a-Asategui, Jon Merladet Urig\"uen and Andrew Ng}
\address{Jorge Fari\~{n}a-Asategui: Section de math\'{e}matiques, Universit\'{e} de Gen\`{e}ve, 
1211 Gen\`{e}ve 4, Switzerland}
 \email{Jorge.Farina-Asategui@unige.ch}
 \address{Jon Merladet Urig\"uen: CGTA, School of Mathematical Sciences, University of Southampton, Highfield, Southampton, SO17~1BJ, United Kingdom}
\email{J.F.Merladet@soton.ac.uk}
\address{Andrew Ng: Mathematisches Institut, Universität Bonn, Endenicher Allee 60, 53115 Bonn, Germany}
\email{\href{mailto:clan@math.uni-bonn.de}{clan@math.uni-bonn.de}}
\thanks{The first author is supported by a postdoctoral grant in mathematics from the Knut och Alice Wallenberg foundation in Sweden. The third author is supported by funding from the European Union (ERC, SATURN, 101076148) and the Deutsche Forschungsgemeinschaft (EXC-2047/1 - 390685813)}
\title{RFRS branch and weakly branch groups}
\begin{document}

\begin{abstract}
We show that the class of RFRS groups, which has been the subject of considerable interest in recent years, is much larger than previously known by exhibiting examples of RFRS branch and weakly branch groups. In particular, this gives the first example of a left-orderable branch group. We also show that the Basilica group is not biorderable, answering a question of Grigorchuk-Kravchenko-Olshanskii. 
\end{abstract}

\maketitle
\section{Introduction}

In Agol's celebrated proof of the virtual fibring conjecture \cite{Agol_haken}, the notion of a RFRS group, introduced by Agol himself in  \cite{Agol2008}, plays a crucial role. Subsequent work on RFRS groups includes connections to more general algebraic fibrings of groups \cites{K20, F24}, a proof of the Gromov--Wise conjecture in the restricted setting of RFRS groups \cite{FisherSanchezPeralta_gromovwise}, the reduction of Remeslennikov's question to the case of RFRS groups \cite{Jaikin_genusFreeSurface}, and a construction of a universal division ring for the group ring of a RFRS group \cite{Jaikin_universality}. It is well-established by now that the algebraic structure of RFRS groups provides extra machinery to attack fundamental questions in geometric group theory, and are in general thought of as a class of tame groups. 
However, what the class of RFRS groups looks like remains relatively poorly understood. In particular, there are few examples that distinguish the classes of special groups and RFRS groups, and all known examples are linear and satisfy the Tits alternative.

Another class of widely studied groups in geometric group theory is the class of branch and weakly branch groups. These provide examples of groups with properties that are considered wild or exotic from the point of view of geometric group theory. A particularly famous example is the (first) Grigorchuk group, a finitely generated group that is of intermediate growth, amenable but not elementarily amenable, and infinite torsion \cite{Grigorchuk}. This was the first example of a group with the first two of those properties, and an early example of a residually finite group with the third. Another well-known example is the Basilica group, which was the first example of an amenable but not sub-exponentially amenable group \cite{BartholdiVirag}. 

Despite the vast amount of examples of branch groups, virtually torsion-free ones are relatively rare. In particular, to the best of the authors' knowledge, there are no known examples of branch groups which are RFRS, residually-(poly-$\Z$), locally indicable, or even left-orderable (these conditions are listed in descending order of strength). For a long time, the main source of virtually torsion-free branch groups was finite-index subgroups of GGS groups, but it was proven by the third author in \cite{Ngvb1} that these groups are never even virtually left-orderable. We remark here that Petschick has informed us in private communication that he is also able to construct locally indicable branch groups. 

In this note, we show the existence of RFRS branch and weakly branch groups, demonstrating that the class of RFRS groups is much wider than previously known. We first prove the following:

\begin{thm} 
\label{thm:main}
The Basilica group is RFRS.
\end{thm}
In fact, we will show that all of the kneading automata groups $\mathfrak{K}(v)$ in \cite{BartholdiNekrashevych_quadratic}, corresponding to iterated monodromy groups of periodic quadratic complex polynomials, are RFRS. The Basilica group is isomorphic to the group $\mathfrak{K}(1)$; see \cref{sec:RFRS} for further details. The groups $\mathfrak{K}(v)$ are known to be amenable by \cite{BKN10} and not elementary amenable by \cite{JuschenkoSteinbergWesolek}. They are also non-linear; compare \cite{Abert_nonlinear,FarinaLinear}. Therefore, we obtain the following corollary to \cref{thm:main}:

\begin{corollary}
\label{corollary: tits alternative}
There are RFRS groups which are amenable but neither elementary amenable nor linear. In particular, RFRS groups need not satisfy the Tits alternative.
\end{corollary}

\cref{corollary: tits alternative} sharply contrasts with the previous examples of RFRS groups in the literature.

Many weakly branch and branch groups satisfy the so-called contracting property, which is a key tool in establishing certain properties like amenability. We adapt the construction of non-contracting groups in \cite{SahaKrishna2024} to show that the RFRS property does not depend on this contracting property:

\begin{thm} 
\label{thm:non-contracting}
There exists a non-contracting weakly regular branch groups which is RFRS.
\end{thm}

In particular, the examples in \cref{thm:non-contracting} are torsion-free, whereas the previous examples of non-contracting weakly branch groups in \cite{SahaKrishna2024} and \cite{Noce2021} are neither torsion nor torsion-free. We do not know whether the groups in \cref{thm:non-contracting} are branch or only weakly branch, and the groups in \cref{thm:main} are known to not be branch. This naturally leads to the question of whether there exist RFRS branch groups. We answer this in the positive as well:

\begin{thm} 
\label{thm:RFRS-branch}
There exist RFRS branch groups.
\end{thm}

The groups in \cref{thm:RFRS-branch} are given by finite-index subgroups of certain growing GGS-groups considered by Skipper and Thillaisundaram in \cite{SkipperThillaisundaram}. These examples contrast with the usual GGS-groups, for which the analogous subgroups are known to not be RFRS, as shown by the third author in \cite{Ngvb1}.

These results are particularly surprising as RFRS groups and branch and weakly branch groups seem to have opposite behaviours. We prove Theorems \ref{thm:main} and \ref{thm:non-contracting} using a simple general criterion for groups acting on trees to be RFRS; see \cref{lemma: RFRS weakly branch}. We also remark that \cref{thm:RFRS-branch} gives the first explicit example of a branch group satisfying the Strong Atiyah Conjecture or the Kaplansky Conjectures on group rings. Since RFRS groups are residually-(poly$\Z$), the branch groups in \cref{thm:RFRS-branch} are also a new type of torsion-free branch groups.

Finitely generated RFRS groups are known to virtually retract onto finitely generated abelian subgroups by \cite[Proposition 2.7(2)]{F24}, so we immediately deduce the following:

\begin{corollary}
\label{corollary: VR}
The branch and weakly branch groups in Theorems \ref{thm:main}, \ref{thm:non-contracting}, and \ref{thm:RFRS-branch} virtually retract onto all of their finitely generated abelian subgroups.
\end{corollary}

\cref{corollary: VR} complements the recent results of the first and second authors in \cite{FarinaMerladet}, who studied the stronger property (LR) in branch groups, i.e. the property that all finitely generated subgroups are virtual retracts. They showed that no finitely generated branch group has the (LR) property and that, for iterated monodromy groups of post-critically finite quadratic polynomials, having property (LR) is equivalent to being virtually abelian. 

It is known that, like being RFRS, the property of being biorderable implies local indicability. However, there are relatively few sources of biorderable groups, and the distinction between RFRS groups and biorderable groups is not well-understood; it is well-known though that neither class is contained in the other. Part of the interest in biorderability stems from being one of the few ways that one is able to prove analogues of L\"uck approximation for $L^2$-invariants in positive characteristic; see \cite{AvramidiOkunSchreve_7manifold}. Thus, one might hope to better understand biorderability within the class of RFRS groups. In particular, it would be interesting to know whether the groups in Theorems \ref{thm:main}, \ref{thm:non-contracting} and \ref{thm:RFRS-branch} are biorderable. Furthermore, there is no known example of a branch or weakly branch group which is biorderable. This led Grigorchuk, Kravchenko, and Olshanskii to ask whether the Basilica group is biorderable in \cite[page 333 after Remark 3.8]{OrderableGri}.

A known obstruction to being biorderable is containing generalised torsion. We provide the following method of detecting generalised torsion in weakly branch groups; see \cref{sec:rooted-trees} for the unexplained terms and notations in the theorem:

\begin{thm}
\label{thm:gentor}
    Let $T$ be a spherically homogeneous rooted tree and $G\le \mathrm{Aut}~T$ a weakly branch group such that there is a vertex $v\in T$ and an element $g\in G$ where $g\cdot v=\{v,w\}$ and $g|_v=g|_w=1$. Then $G$ contains generalised torsion. 
\end{thm}

\cref{thm:gentor} applies to many weakly branch groups. In particular, it applies to the Basilica group, hence answering the aforementioned question of Grigorchuk, Kravchenko, and Olshanskii in the negative. We do not know whether the examples of \cref{thm:RFRS-branch} are biorderable.

We conclude the introduction by posing some open questions motivated by the results in this note. The first is a natural follow-up to the question of Grigorchuk, Kravchenko, and Olshanskii:

\begin{question}
Does there exist a biorderable branch or weakly branch group?
\end{question}

Since branch groups are the main source of residually finite groups of intermediate growth, we also ask the following:

\begin{question}
    Does there exist a RFRS group of intermediate growth?
\end{question}

Note that the groups in Theorems \ref{thm:main} and \ref{thm:non-contracting} contain free semigroups, so they are all of exponential growth. The growth of the groups in \cref{thm:RFRS-branch} is still open. Indeed, little is known about the growth of GGS-groups, even in the non-growing case.

\subsection*{Organisation}
In \cref{sec:rooted-trees} we recall the basic notions of groups acting on rooted trees which we shall need in the subsequent sections. Then, in \cref{sec:RFRS}, we prove Theorems \ref{thm:main} and \ref{thm:gentor}, which are then used to show that the Basilica group is not biorderable. \cref{sec:non-contracting} is devoted to proving \cref{thm:non-contracting}, while in \cref{section: rfrs branch} we prove \cref{thm:RFRS-branch}.

\section{Preliminaries on groups acting on rooted trees} \label{sec:rooted-trees}

For the convenience of the reader, we give here a brief introduction to groups acting on rooted trees.

\subsection{Tree automorphisms}

Let $T$ be a rooted tree where each vertex has at least $2$ descendants. We say that $T$ is \textit{spherically homogeneous} if all the vertices at the same distance from the root have the same degree. Vertices at distance $n\ge 0$ from the root form the \textit{$n$-th level} of the tree. If all the vertices but the root have degree $d+1$ and the root has degree $d$, then we say that $T$ is the \textit{$d$-adic tree}. Given a vertex $v\in T$, we denote by $T_v$ the subtree rooted at $v$. We shall write $vu$ with $u\in T_v$ to denote the vertices of $T_v$ viewed as vertices in $T$.

Let us write $\mathrm{Aut}~T$ for the group of automorphisms of $T$ fixing the root. Note that these automorphisms act by permuting vertices at the same level of $T$. Now, let us consider a subgroup $G\le \mathrm{Aut}~T$. For $v\in T$ and $n\ge 0$, we write $\mathrm{st}_G(v)$ and $\mathrm{St}_G(n)$ for the stabiliser of $v$ and the pointwise stabiliser of the level $n$ in $G$ respectively. Now, given a vertex $v\in T$ and $g\in G$, we define the \textit{section of $g$ at $v$} as the unique automorphism $g|_v\in \mathrm{Aut}~T_v$ such that
$$(vu)^g=v^gu^{g|_v}$$
for every $u\in T_v$. If $T$ is $d$-adic, then $T_v$ is isomorphic to $T$ for every $v\in T$ and we identify $g|_v$ with an element in $\mathrm{Aut}~T$. In this case, we obtain an isomorphism $\mathrm{Aut}~T\to \mathrm{Aut}~T\wr \mathrm{Sym}(d)$ given by
$$g\mapsto (g|_1,\dotsc,g|_d)\sigma,$$
where $1,\dotsc,d$ denote the vertices at the first level of $T$ and $\sigma$ denotes the permutation induced by the action of $g$ on the first level of $T$. We shall use this isomorphism to define elements of $\mathrm{Aut}~T$ recursively.

\subsection{Self-similarity and branching properties}

We say that a group $G\le\mathrm{Aut}~T$ is \textit{self-similar} if $g|_v\in G$ for every $v\in T$ and $g\in G$. We say that $G$ is \textit{level-transitive} if $G$ acts transitively on every level of the tree, and call $g\in G$ level-transitive if $\langle g \rangle$ is level-transitive. Note that a level-transitive group is infinite.

For $v\in T$, we define the \textit{rigid vertex stabiliser} $\mathrm{rist}_G(v)$ as 
the subgroup of $G$ consisting of those elements whose support is contained in $T_v$, i.e. they fix every vertex outside $T_v$. For $n\ge 0$, the \textit{rigid level stabiliser} $\mathrm{Rist}_G(n)$ is simply the direct product of the rigid vertex stabilisers of vertices at level $n$. A level-transitive group $G$ is said to be \textit{weakly branch} if $\mathrm{Rist}_G(n)\ne 1$ for every $n\ge 0$, and \textit{branch} if $\mathrm{Rist}_G(n)$ is of finite index in $G$ for every $n\ge 0$. Furthermore, if $G$ is self-similar and level-transitive, then we say that $G$ is \textit{weakly regular branch over a subgroup $N\ne 1$} if $\mathrm{rist}_N(v)|_v\ge N$ for every $v\in T$, and \textit{regular branch} if $N$ is of finite index in $G$. Under the above indentification, the condition on the subgroup $N$ reads simply as $N\ge N\times\overset{d}{\ldots}\times N$.

\section{RFRS, generalised torsion and biorderability} \label{sec:RFRS}

In this section, we recall Agol's notion of a RFRS group and show sufficient conditions for a branch or weakly branch group to be RFRS. Furthermore, we study generalised torsion in weakly branch groups and apply our results to well-studied examples of weakly branch groups in the literature.

\subsection{RFRS weakly branch groups}

Let us first give a definition of RFRS groups:

\begin{definition}[RFRS]
    A group is said to be RFRS if it is residually-\{virtually abelian and poly-$\mathbb{Z}$\}.
\end{definition}
Note that this definition is equivalent to Agol's original definition by \cite[Theorem~6.3]{OkunSchreve}. Examples of RFRS groups include special groups (in the sense of \cite{HaglundWise2008}), certain complex hyperbolic lattices \cite{AgolStover_RFRS}, the wreath product $\mathbb{Z} \wr \mathbb{Z}$ \cite[Example~3.11]{FisherSanchezPeralta_gromovwise}, and direct products thereof. A recent preprint \cite{HuangWuYe} shows that graph products of (virtually) RFRS groups are again (virtually) RFRS, and another recent preprint shows that pure braid groups are RFRS \cite{WuYe}. All of these examples are linear (see \cite{BerlaidelaNuez} for the graph product case), and thus the amenable ones are elementary amenable by the Tits alternative.

In this paper, we focus on branch and weakly groups, and our main goal is to give examples of RFRS groups among those. The following lemma gives sufficient conditions for a branch or weakly branch group to be RFRS:

\begin{lemma}
    \label{lemma: RFRS weakly branch}
    Let $T$ be the $d$-adic tree and $G\le \mathrm{Aut}~T$ be a finitely generated self-similar group such that:
    \begin{enumerate}
        \item[(i)] $G/\mathrm{St}_G(1)$ is abelian;
        \item[(ii)] $G/G'$ is free abelian;
        \item[(iii)] $G$ is weakly regular branch over $G'$.
    \end{enumerate}
    Then $G$ is $\mathrm{RFRS}$.
\end{lemma}
\begin{proof}
By (iii), we may the define the filtration $$L_0:=G,\quad L_1:=G'\quad \text{and}\quad L_n:=L_{n-1}\times\overset{d}{\ldots}\times L_{n-1}$$
in $G$. By (i), we have $L_n\le \mathrm{St}(n)$, and hence $\bigcap_n L_n=1$. Furthermore, every quotient $G/L_n$ is virtually abelian, so it is enough to show that $L_{n-1}/L_n$ is finitely generated free abelian, and thus poly-$\mathbb{Z}$. What is more, by (i) and (iii) we get that $L_n/L_{n+1}$ embeds into $ L_{n-1}/L_n \times\overset{d}{\ldots}\times L_{n-1}/L_n$. Thus, arguing by induction it is enough to show that $L_0/L_1$ is finitely generated free abelian. This is precisely (ii). 
\end{proof}

\cref{lemma: RFRS weakly branch} applies to a wide class of weakly branch groups. In particular, it applies to the $\mathfrak{K}(v)$ groups defined by Bartholdi and Nekrashevych in \cite{BartholdiNekrashevych_quadratic}. Let us recall the definition of these groups.

Let $T$ be the 2-adic tree. Let us consider $v:=x_1x_2\ldots x_{n-1}$ a non-empty word over the binary alphabet $\{0,1\}$. We denote by $\mathfrak{K}(v)$ the subgroup of $\mathrm{Aut}~T$ generated by the elements $a_1, \ldots, a_n$ defined recursively by
\[a_1=(1, a_n)(1\,2)\quad\text{and}\quad
a_{i+1}=\begin{cases}(a_i, 1), & \text{ if }x_i=0;\\
  (1, a_i), & \text{ if }x_i=1;\end{cases}\text{ when }1\le i<n.
\]

The groups $\mathfrak{K}(v)$ are bounded automata groups and thus amenable by the main result in \cite{BKN10}. In fact, each group $\mathfrak{K}(v)$ corresponds precisely to the iterated monodromy group of a periodic quadratic polynomial, as periodic quadratic topological polynomials cannot be obstructed. Thus the following proves \cref{thm:main}:

\begin{corollary}
The group $\mathfrak{K}(v)$ is $\mathrm{RFRS}$ for any kneading sequence $v$.
\end{corollary}
\begin{proof}
First note that the quotient $\mathfrak{K}(v)/\mathrm{St}_{\mathfrak{K}(v)}(1)$ is cyclic of order 2. Secondly, the abelianisation of $\mathfrak{K}(v)$ is free abelian by \cite[Proposition 3.3]{BartholdiNekrashevych_quadratic}. Lastly, by \cite[Theorem 3.12]{BartholdiNekrashevych_quadratic}, the group $\mathfrak{K}(v)$ is weakly regular branch over its commutator subgroup $\mathfrak{K}(v)'$. Thus the group $\mathfrak{K}(v)$ satisfies all the assumptions in \cref{lemma: RFRS weakly branch}.
\end{proof}
\begin{proof}[Proof of \cref{corollary: tits alternative}]
We note that none of the groups $\mathfrak{K}(v)$ are elementary amenable by \cite[Theorem~1.6]{JuschenkoSteinbergWesolek}, as they can be shown to be balanced generalised Basilica groups in the sense of \cite{JuschenkoSteinbergWesolek}. Furthermore, they are not linear by a result of Abért in \cite{Abert_nonlinear}; see \cite{FarinaLinear} for a generalisation. Thus, we have proved that there are weakly branch, non-linear and amenable but not elementary amenable groups which are RFRS. This finishes the proof of \cref{corollary: tits alternative}. \end{proof}

\subsection{Generalised torsion in weakly branch groups}

Here we prove our results concerning biorderability. The main known obstruction for a group to be biorderable is that it contains generalised torsion:

\begin{definition}[Generalised torsion]
A non-trivial element $g\in G$ is \textit{generalised torsion} if there exist $h_1,\dotsc,h_r\in G$ such that $g^{h_1}\dotsb g^{h_r}=1$.
\end{definition}

We now prove \cref{thm:gentor}, restated here for the convenience of the reader, which gives sufficient conditions to obtain generalised torsion in weakly branch groups:

\begin{thm}
\label{thm: generalised torsion in weakly branch groups}
Let $T$ be a spherically homogeneous rooted tree and $G\le \mathrm{Aut}~T$ a weakly branch group such that there is a vertex $v\in T$ and an element $g\in G$ where $g\cdot v=\{v,w\}$ and $g|_v=g|_w=1$. Then $G$ contains generalised torsion. 
\end{thm}
\begin{proof}
As $G$ is weakly branch, let us consider $y\in\mathrm{rist}_G(v)$ and fix $h:=y|_v$. Now $y^g\in \mathrm{rist}_G(v^g)=\mathrm{rist}_G(w)$ and $y^g|_w=h$ as $g$ has trivial sections at both $v$ and $w$. Thus $y^{g^2}=y$ as $w^{g}=v$. Now we define
$$c:=[y,g]=y^{-1}y^g\ne 1$$
and show that $c$ is a generalised torsion element. Indeed
\begin{align*}
cc^g&=y^{-1}y^g (y^g)^{-1} y^{g^2}=y^{-1}y=1.\qedhere
\end{align*}
\end{proof}

\begin{remark}
In fact, the proof of \cref{thm: generalised torsion in weakly branch groups} shows that $G$ contains a Klein bottle subgroup $\langle c,g\rangle$. 
\end{remark}

\cref{thm: generalised torsion in weakly branch groups} applies to all the groups $\mathfrak{K}(v)$:

\begin{corollary}
\label{corollary: generalised torsion in kneading automata}
The group $\mathfrak{K}(v)$ contains generalised torsion for any kneading sequence $v$. In particular, it is not biorderable.
\end{corollary}
\begin{proof}
It is enough to note that these are all weakly branch by \cite[Theorem 3.12]{BartholdiNekrashevych_quadratic} and that the generator $a_1$ has two $a_1$-orbits of size 2 at level 2 and only one non-trivial section at level 2. Thus, it has precisely one $a_1$-orbit of size two where both of its sections are trivial. Hence $\mathfrak{K}(v)$ satisfies the assumptions of \cref{thm: generalised torsion in weakly branch groups}.
\end{proof}

 \cref{corollary: generalised torsion in kneading automata} applies to the Basilica group $\mathfrak{K}(1)$, answering the question of Grigorchuk, Kravchenko and Olshanskii in \cite[Page 333]{OrderableGri} in the negative.

\section{A non-contracting RFRS weakly regular branch group} 
\label{sec:non-contracting}

In this section, we construct a non-contracting weakly regular branch groups which is RFRS, in contrast to the contracting examples exhibited in the previous section. We will call this group $G_3$. The construction is inspired by the construction of Saha and Krishna in \cite[Section~3]{SahaKrishna2024}.

\subsection{The definition of $G_3$}

Let $\sigma:=(1\,2\, 3)$. We define $G_3$ to be the group acting on the 3-adic tree generated by three elements
$$a_1\coloneq(a_1,a_2,1),\quad a_2\coloneq(1,a_2,a_3)\sigma, \quad a_3\coloneq(a_1,1,a_3).$$

We write $A:=\{a_1,a_2,a_3\}$ and $S:=A\cup A^{-1}$. We call the generators with a non-trivial action on the first level the \textit{acting generators} and those with a trivial action the \textit{non-acting generators}. Note that only $a_2$ is an acting generator. For $a_j \in A$ and for a word $w$ in $S$, we denote $|w|_{a_j}$ to be the exponent sum of $a_j$ in $w$. Furthermore, since $G_3$ is self-similar, there exist words $w_1, w_2, w_3$ on $S$ and $j \in \{0,1,2\}$ such that
\[
w = (w_1,w_2,w_3)\sigma^j.
\]
Throughout this section, all subindices $i$ in $a_i$ are taken modulo 3, with representatives in $\{1,2,3\}$. We collect basic properties of $G_3$ below (note that the latter already appeared in \cite[Remark~3.2]{SahaKrishna2024} and it is proved in the same way as the proof does not depend on the action on the first level):
\begin{remark}
\label{remark: words in G3}
Let $w = (w_1,w_2,w_3)\sigma^i\in G_3$ be as above. Then the following hold:
\begin{enumerate}

\item[(i)] if $i\ne 0$, the sections of $w^3$ on the first level are cyclic permutations of $w_1 w_2 w_3$;
\item[(ii)] for $ 1\le j \le 3 $, if $ b_j\coloneq |w|_{a_j}$, then $ |w_1 w_2 w_3|_{a_j} = b_{j} + b_{j-1}$;

\item[(iii)] for $ 1\le j \le 3 $,
\[
|w|_{a_{j}} = \frac{1}{2}(-|w_1 w_2 w_3|_{a_{j-1}} + |w_1 w_2 w_3|_{a_j} + |w_1 w_2 w_3|_{a_{j+1}}).
\]
\end{enumerate}
\end{remark}

In the rest of this section we will establish a number of properties of $G_3$ in order to apply \cref{lemma: RFRS weakly branch}.

\subsection{Abelianisation}

We shall prove that $G_3$ has free abelianisation. First, we need the following:

\begin{lemma}\label{lemma:d3}

    For $r\ge 0$, the element $a_2^{3^r}$ fixes the level $r$ of the tree pointwise and its sections at level $r$ act as $\sigma^{b_{r,2}}$ on level 1, for some $b_{r,2} \not\equiv 0 \pmod{3}$. In particular, the element $a_2$ is level-transitive.
\end{lemma}
\begin{proof}
By \Cref{remark: words in G3} (i) and (ii), for $j=1,2,3$ and $r\ge 0$, the number of occurrences of $a_j$ in each section of $a_2^{3^r}$ at level $r$ are all equal. We denote this common number by $b_{r,j}$. Then, if $b_{r,2}\ne 0$ for all $r\ge 0$, the element $a_2^{3^r}$ acts as $\sigma^{b_{r,2}}\ne 1$ on the descendants of each vertex at level $r$, i.e. transitively. Hence, it suffices to prove that $b_{r,2} \not\equiv 0 \pmod{3}$ for all $r\ge 1$.

By \Cref{remark: words in G3} (i) and (ii), we obtain the recurrence relation
\begin{equation*}
\begin{pmatrix}
b_{r+1,1}\\[2pt]
b_{r+1,2}\\[2pt]
b_{r+1,3}
\end{pmatrix}
=
M
\begin{pmatrix}
b_{r,1}\\[2pt]
b_{r,2}\\[2pt]
b_{r,3}
\end{pmatrix}, 
\end{equation*}
where 
\begin{equation*}
M=
\begin{pmatrix}
1 & 0 & 1\\
1 & 1 & 0\\
0 & 1 & 1
\end{pmatrix} \quad\text{and}\quad \mathbf{b}\coloneq \begin{pmatrix}
b_{0,1}\\[2pt]
b_{0,2}\\[2pt]
b_{0,3}
\end{pmatrix} = \begin{pmatrix}
0\\[2pt]
1\\[2pt]
0
\end{pmatrix}.
\end{equation*}
Now write
\begin{equation*}
M= I+A:= I + 
\begin{pmatrix}
0 & 0 & 1\\
1 & 0 & 0\\
0 & 1 & 0
\end{pmatrix},
\end{equation*}
where $I$ is the identity matrix. Then 
\[
M^3 = (I + A)^3 \equiv I + A^3 \equiv 2I \equiv -I \pmod{3}.
\]
This means that $b_{r,2} \equiv -b_{r-3,2} \pmod{3}$ for every $r\ge 3$. Thus, it is enough to show that $b_{0,2},b_{1,2},b_{2,2}\not\equiv 0~(\mathrm{mod}~3)$. These values can be read off directly from $\mathbf{b},M\mathbf{b},M^2\mathbf{b}$ to be $1,1,1$ respectively, concluding the proof.
\end{proof}

Now, we use a similar approach of Saha and Krishna to prove the following:

\begin{lemma}
\label{lemma: properties of Gd}
In $G_3$,
\begin{enumerate}
    \item[(i)] each generator is of infinite order;
    \item[(ii)] if $w$ is a non-trivial word with letters in $A$, then $w\ne 1$;
    \item[(iii)] if $w=1$ is a relator in $G_3$, then $|w|_a=0$ for all $a \in A$.
\end{enumerate}
\end{lemma}
\begin{proof}
Let us prove (i) first. Elements $a_1$ and $a_3$ act trivially on levels 1 and 2 respectively and contain $a_2$ as a section on the respective level. So $a_1^n$ and $a_3^n$ have $a_2^n$ as a section, thus it suffices to prove that $a_2$ is of infinite order. This follows directly from \cref{lemma:d3} as level-transitive elements have infinite order.

For part (ii), we argue similarly to Saha and Krishna in \cite[Theorem 3.9]{SahaKrishna2024}. If $|w|_A=1$, then $w\ne 1$. Now, we let $|w|_A=n+1$ and we may assume by induction that for any non-trivial word $u$ with $1\le |u|_A\le n$, we have $u\ne 1$. By (i), we may assume that $w$ is not a power of a generator, i.e. it contains a subword of the form $a_ia_j$ with $i\ne j$. By taking a cyclic conjugate of $w$ if needed, we may assume that $a_i$ is non-acting. Taking indices modulo 3, then either $j \equiv i-1$ or $j \equiv i+1$. In the former case, $a_ia_j|_j=a_j$. In the latter, $a_ia_j|_i=a_i$. In both cases, there is a section of $a_ia_j$ of length one with respect to $A$ and thus $w$ has a non-trivial section with length strictly less than $w$ with respect to $A$. We can then apply the induction hypothesis to this section to show that it is non-trivial, which implies that~$w$ is itself non-trivial.

Part (iii) can be proven exactly as Saha and Krishna in \cite[Theorem 4.1]{SahaKrishna2024}. Arguing by induction, we consider $w=1$ with $|w|_S=n+1$ and by considering a cyclic conjugate of $w$ if needed we may assume that $w=w_0a_i^{-1}a_j$ with $|w_0|_S\le |w|_S-2$ and $i\ne j$. Then a direct computation shows that all the sections of $a_i^{-1}a_j$ have length at most 1 and therefore the sections of $w=(w_1,w_2,w_3)$ have length at most $|w_0|+1\le n$. Thus, by induction they all satisfy $|w_i|_a=0$ for each $a\in A$ as $w_i=1$ from $w=1$. In particular $|w_1w_2w_3|_a=0$ for any $a\in A$ and thus $|w|_a=0$ by \cref{remark: words in G3} (iii). 
\end{proof}

The following was proved by Saha and Krishna for the groups they considered in \cite{SahaKrishna2024}, but applies more generally to any group satisfying property (iii) in \cref{lemma: properties of Gd}:

\begin{proposition}[{see \cite[Theorem 4.3]{SahaKrishna2024}}]
    Let $G$ be a group with a generating set $A$. Let $S:=A\cup A^{-1}$ and assume further that $G$ is such that if $w=1$ is a relator in $G$, then $|w|_S=0$. Then $G/G'$ is free abelian of rank $|A|$.
\end{proposition}

Now Lemmata \ref{lemma: properties of Gd} and \ref{prop:GGSfreeab} yield that $G_3$ has free abelianisation:

\begin{corollary}
\label{corollary: G3 free abelianisation}
    We have $G_3/G_3'\cong \mathbb{Z}\times\mathbb{Z}\times\mathbb{Z}$.
\end{corollary}

\subsection{Fractality and branching structures}

First, we show that $G_3$ is strongly fractal:

\begin{lemma}
\label{lemma: G3 sf}
The group $G_3$ is strongly fractal.
\end{lemma}
\begin{proof}
To check strong fractality, as the action on the first level is cyclic, one only needs to check fractality. As $G_3$ acts transitively on the first level, it is enough to check that $\mathrm{st}_{G_3}(1)|_1=G_3$, as this will already yield level-transitivity (which also follows from \cref{lemma:d3}). Note that
$$a_1|_1=a_1\quad a_3^{a_2}|_1=a_3\quad a_2^3|_1=a_2a_3,$$
so we are done, as $G_3=\langle a_1,a_2,a_2a_3\rangle$. 
\end{proof}

Now, we also show that $G_3$ is weakly regular branch over its commutator subgroup:

\begin{lemma}
\label{lemma: G3 weak reg branch}
The group $G_3$ is weakly regular branch over $G_3'$.
\end{lemma}
\begin{proof}
First, note that
$$a_3^{a_2}=(a_3,a_1,1).$$
and therefore we have
$$[a_3,a_3^{a_2}]=([a_1,a_3],1,1).$$
Similarly
$$a_1^{a_2^{-1}}=(a_2,1,a_3a_1a_3^{-1})$$
and thus
$$[a_1,a_1^{a_2^{-1}}]=([a_1,a_2],1,1).$$
Lastly, note that
$$[a_1^{a_2^{-1}},a_3^{a_2}]=([a_2,a_3],1,1).$$
Therefore, by fractality we get
$$\psi(G_3')\ge G_3'\times G_3'\times G_3',$$
as $G_3'=\langle [a_1,a_2],[a_1,a_3],[a_2,a_3]\rangle^{G_3}$.
\end{proof}

We leave open whether the group $G_3$ is branch or not:

\begin{question}
\label{question: G3 branch}
Is the group $G_3$ branch?
\end{question}

We are now in a position to prove \cref{thm:non-contracting}.

\begin{proof}[Proof of \cref{thm:non-contracting}]

First, let us show that $G_3$ is non-contracting. By \cref{lemma: properties of Gd} the element $a_1$ is of infinite order. As $a_1$ fixes the leftmost vertex $1\in T$ and $a_1|_1=a_1$, we get that $G_d$ is non-contracting by \cite{DavisElderReeves}.

Now, we have that $G_3$ is self-similar, it acts as a cyclic group of order 3 on the first level of the 3-adic tree, it has infinite free abelianisation by \cref{corollary: G3 free abelianisation} and it is weakly regular branch over its commutator subgroup by \cref{lemma: G3 weak reg branch}. Hence $G_3$ is RFRS by \cref{lemma: RFRS weakly branch}.
\end{proof}

\section{RFRS branch groups}
\label{section: rfrs branch}

In this section we show that many of the growing GGS groups considered by Skipper and Thillaisundaram in \cite{SkipperThillaisundaram} have finite-index subgroups which are both branch and RFRS, yielding the first examples of RFRS branch groups.

\subsection{Growing GGS groups}

For the convenience of the reader, we recall the definition of growing GGS groups from \cite{SkipperThillaisundaram}.

Let $T$ be the spherically homogeneous rooted tree, where the vertices at level $n-1$ have exactly $p^{m_n}$ descendants for some strictly increasing sequence of natural numbers $\{m_n\}_{n\ge 1}$. Acting on the subtree rooted at a vertex at level $n-1$ of $T$, we define the automorphisms $a_{n}$ and $b_n$, where
$$a_{n}=(1,\dotsc,1)(1\,2\,\dotsb\,p^{m_n}),$$
and for $e_1,\ldots,e_{p^{m_1}-1}\in \{0,\pm 1,\dotsc,\pm (p^{m_2}-1)\}$ with not all $e_i$ being zero, we define the directed automorphisms $b_n$ recursively as
\[
b_{n}=(a_{n+1}^{\,e_1},a_{n+1}^{\,e_2},\ldots, a_{n+1}^{\,e_{p^{m_1}-1}}, 1,\dotsc,1,b_{n+1}).
\]
Then the \emph{growing GGS-group}~$G=G_{\mathbf{e}} \le \mathrm{Aut}(T)$ with defining vector $\mathbf{e}=(e_1,\ldots,e_{p^{m_1}-1})$ is the group generated by the rooted automorphism~$a_1$ and the directed automorphism~$b_1$. We also write $G_n$ for the $n$th shifted group, i.e. the growing GGS-group generated by $a_{n}$ and~$b_n$ which acts on the subtree rooted at a vertex at level $n-1$ of $T$. Note that $G_1=G$  and $\mathrm{St}_{G_n}(1) \le G_{n+1} \times \cdots \times G_{n+1}$.

Following \cite{SkipperThillaisundaram}, let $\mathcal{F}$ be the set of defining vectors that are non-zero modulo~$p$. For $\mathbf{e}\in\mathcal{F}$, we define
\[
Y(\mathbf{e})=\{i\in\{1,\ldots, p^{m_1}-1\}\,\mid \,e_i\not\equiv 0\pmod p\},
\]
and for simplicity we will just write $Y$ in the sequel. Combining \cite[Proposition 3.5, Lemmata 3.12 and 3.16 and Theorem 3.19]{SkipperThillaisundaram} we deduce the following:

\begin{thm}
\label{theorem: all we need from ggs growing}
Let $G$ be a growing $\mathrm{GGS}$-group defined by a vector $\mathbf{e}\in \mathcal{F}$, and suppose that there exists $i\in Y$  with $p^{m_1}-i\notin Y$. Then
\begin{enumerate}
\item[(i)] $G$ is branch;
\item[(ii)] we have $G_n'\ge G_{n+1}'\times\overset{p^{m_n}}{\ldots} \times G_{n+1}'$ for every $n\ge 1$;
\item[(iii)] we have $G_n/G_n'\cong C_{p^{m_1}}\times\mathbb{Z}$. 
\end{enumerate}
\end{thm}

\subsection{RFRS subgroups}

Our goal is to prove the following, which is a more concrete version of \cref{thm:RFRS-branch}.

\begin{thm}
\label{thm:RFRSGGS}
Let $G$ be a growing $\mathrm{GGS}$-group defined by a vector $\mathbf{e}\in \mathcal{F}$, and suppose that there exists $i\in Y$  with $p^{m_1}-i\notin Y$. Let $H_n\coloneq \langle a_nb_n, G_n'\rangle\le G_n$ for $n\ge 1$. Then $H_n$ is a RFRS branch group. 
\end{thm}

Note that $H_n$ is finitely generated as it has finite index in $G_n$. Note also that for non-growing GGS groups, the same choice of $H:=\langle ab, ba\rangle$ gives rise to a torsion-free branch group, which is however not RFRS by \cite{Ngvb1}. 

To prove \cref{thm:RFRSGGS}, we shall need the following lemma:

\begin{lemma} \label{prop:GGSfreeab}
Let $G$ be a growing $\mathrm{GGS}$-group defined by a vector $\mathbf{e}\in \mathcal{F}$ and suppose that there exists $i\in Y$  such that $p^{m_1}-i\notin Y$. Then $G_n'/G_{n+1}' \times \overset{p^{m_n}}\dots\times G_{n+1}'$ is free abelian for every $n\ge 1$.
\end{lemma}
\begin{proof}
By \cref{theorem: all we need from ggs growing}, we have that $G_{n+1}' \times \overset{p^{m_n}}\dots\times G_{n+1}'$ is a subgroup of $G_n'$. Furthermore, note that $$G_n'/G_{n+1}' \times \overset{p^{m_n}}\dots\times G_{n+1}' \hookrightarrow (G_{n+1} \times \overset{p^{m_n}}\dots\times G_{n+1})/(G_{n+1}' \times \overset{p^{m_n}}\dots\times G_{n+1}') = \prod_{i=1}^{p^{m_n}}(G_{n+1}/G_{n+1}'),$$
which is a finitely generated abelian group. Hence, it suffices to show that $G_n'/G_{n+1}' \times \overset{p^{m_n}}\dots\times G_{n+1}'$ is torsion-free. Since $G_n' \leq \mathrm{St}_{G_n}(1)=\langle b_n, b_n^{a_n}, \dots, b_n^{a_n^{p^{m_n}-1}}\rangle$, any element of  $G_n'$ can be written as a word in $b_n, b_n^{a_n}, \dots, b_n^{a_n^{p^{m_n}-1}}$. Suppose that $g=w(b_n, b_n^{a_n}, \dots, b_n^{a_n^{p^{m_n}-1}})$ represents a torsion element of $G_n'/G_{n+1}' \times \overset{p^{m_n}}\dots\times G_{n+1}'$. Since $b_{n+1}$ has infinite order in $G_{n+1}/G_{n+1}'$, the sum of exponents of $b_{n+1}$ in each section must sum to zero. Among the sections of $b_n$, only the final one contains non-trivial powers of $b_{n+1}$, and similarly each conjugate $b_n^{a_n^i}$ of $b_n$ has exactly one section involving a non-trivial power of $b_{n+1}$, which is different for each $i\in \{0,1,\dotsc, p^{m_n}-1\}$. Hence, if the sum of exponents of $b_{n+1}$ in each section is zero, the total exponent sum of each conjugate $b_n^{a_n^i}$ in $w$ must be zero. However, this means that 
$$w\in \mathrm{St}_{G_n}(1)'\le G_{n+1}'\times\overset{p^{m_n}}{\dotsb}\times G_{n+1}'$$
and thus $w$ is trivial in the quotient $G_n'/G_{n+1}' \times \overset{p^{m_n}}\dots\times G_{n+1}'$.
\end{proof}

\begin{proof}[Proof of \cref{thm:RFRSGGS}]
As in the proof of \cref{lemma: RFRS weakly branch}, we define the filtration
$$L_0:=H_n,\quad L_1:=G_n'\quad \text{and}\quad L_{i}:=G_{n-1+i}'\times \overset{p^{m_n}}\dots\times G_{n-1+i}'$$
for all $i\ge 2$. This is a well-defined filtration of $H_n$ since $G_n' \leq H_n$ and $G_n'\ge G_{n+1}'\times\overset{p^{m_n}}{\dotsb}\times G_{n+1}'$ for every $n\ge 1$, as explained in the proof of \cref{prop:GGSfreeab}. Clearly $L_i \leq \mathrm{St}_G(i)$, and thus $\bigcap L_i = \{1\}$. As in \cref{lemma: RFRS weakly branch}, it suffices to show that each $L_i/L_{i+1}$ is free abelian for $i\ge 0$. For $i\ge 1$, this holds by \cref{prop:GGSfreeab}. For $i=0$, this follows from the fact that $H_n$ is the preimage of $\langle (1,1) \rangle$ in the abelianisation $G_n/G_n'\cong C_{p^{m_1}}\times\mathbb{Z}$, and thus $H_n/G_n'\cong \mathbb{Z}$.

Lastly, since $H_n$ is finite index in $G_n$ and $G_n$ is branch by \cref{theorem: all we need from ggs growing}, the rigid level stabilisers of $H_n$ are also of finite index in $H_n$. Hence it suffices to check the level transitivity of $H_n$. The proof of \cite[Lemma 3.9]{SkipperThillaisundaram} applies verbatim, since $H_n$ acts transitively on the first level by construction.
\end{proof}

\subsection*{Acknowledgements} This work is the result of the workshop ``Branch groups: subgroups, rigidity, topologies$"$, which was supported by the Spanish Ministry of Science (grant code PID2024-155800NB-C31) and by the European Research Council (grant code SATURN, 101076148). The authors are very grateful to Dominik Francoeur, Alejandra Garrido and Tatiana Nagnibeda for organising such a wonderful workshop. The authors thank J. Moritz Petschick for helpful correspondence about locally indicable branch groups. The third author is extremely grateful to Volodymyr Nekrashevych for many enlightening discussions throughout the workshop. The third author also thanks Sam Fisher for informative conversations on RFRS groups, and Giles Gardam for pointing out the Tits alternative.

\subsection*{AI statement}
No AI was used in this paper.

\bibliographystyle{alpha}
\bibliography{refs}
\end{document}